\documentclass[11pt]{scrartcl}
\usepackage[utf8]{inputenc}
\RequirePackage[T1]{fontenc}

\usepackage{amssymb}
\usepackage{microtype}
\usepackage{amsmath}
\usepackage{amssymb}
\usepackage{amsfonts}
\usepackage{mathtools}
\usepackage[hyphens]{url}
\usepackage{amsthm}
\usepackage{thmtools}
\usepackage[mathscr]{euscript}
\usepackage{thm-restate}
\usepackage{dsfont}

\usepackage{tikz}
\usetikzlibrary{calc}
\usetikzlibrary{hobby}
\usepackage{xcolor}
\usepackage{subcaption}
\pgfdeclarelayer{background}
\pgfdeclarelayer{foreground}
\pgfsetlayers{background,main,foreground}

\usepackage{stmaryrd}
\usepackage{hyperref}
\usepackage{cleveref}

\usepackage{nicefrac}
\usepackage{textpos}
\newcommand{\Ex}{\mathbb E}
\usepackage{graphicx}
\usepackage{titling}
\usepackage{xspace}
\usepackage{macros}

\usepackage{enumitem}
\newcommand{\mad}{\operatorname{mad}}
\hypersetup{
colorlinks=true,
linkcolor=AO!65!black,
citecolor=AO!65!black,
urlcolor=AppleGreen!65!black,
bookmarksopen=true,
bookmarksnumbered,
bookmarksopenlevel=2,
bookmarksdepth=3
}

\title{Graphs with large fractional chromatic number and tiny Hall ratio}
\predate{}
\date{}
\postdate{}

\preauthor{}
\DeclareRobustCommand{\authorthing}{
    \begin{center}
        James Davies\thanks{Institute of Mathematics, Leipzig University, Augustusplatz 10, 04109 Leipzig, Germany
        \href{mailto:jgdavies@uwaterloo.ca}{jgdavies@uwaterloo.ca}.
        Supported by the Alexander von Humboldt Foundation in the framework of the Alexander von Humboldt Professorship of Daniel Král' endowed by the Federal Ministry of Education and Research.
        } \hspace{1cm}
	    Meike Hatzel\thanks{Department of Mathematics, Technical University of Darmstadt, Darmstadt, Germany, \href{mailto:research@meikehatzel.com}{research@meikehatzel.com}. During this research Meike Hatzel was partly supported by the Institute for Basic Science (IBS-R029-C1).} 
\hspace{1cm}
	    Liana Yepremyan\thanks{Department of Mathematics, Emory University, \href{mailto: lyeprem@emory.edu}{lyeprem@emory.edu}.  Research was partially supported by the National Science Foundation grant 2247013: Forbidden and Colored Subgraphs.}
\end{center}}
\author{\authorthing}
\postauthor{}

\newif\ifcomment
\commentfalse
\commenttrue

\renewcommand{\epsilon}{\varepsilon}

\renewcommand{\emph}[1]{\textcolor{violet}{\textit{#1}}}

\begin{document}

\maketitle

\begin{abstract}
    We prove a conjecture of Walczak that there are graphs with arbitrarily large fractional chromatic number and Hall ratio arbitrarily close to 2. 
\end{abstract}

\section{Introduction}

For a graph $G$, we let \emph{$v(G)$} denote its number of vertices, \emph{$e(G)$} its number of edges, \emph{$\alpha(G)$} its independence number, and \emph{$\chi(G)$} its chromatic number.
The \emph{Hall ratio} of a graph $G$, \emph{$\rho(G)$}, is the maximum of $v(H)/\alpha(H)$ over
all non-empty subgraphs $H$ of~$G$.

Given a non-negative vertex-weight function $w: V (G) \rightarrow [0, \infty)$, for a vertex subset~$S\subseteq V(G)$, we define $w(S) \coloneqq \sum_{v\in S}{w(v)}.$
For a graph $G$, denote by \emph{$\mathcal{I}(G)$} all its \emph{independent sets}.
Using LP duality, the \emph{fractional chromatic number} of a graph $G$ is defined as follows

$$\chi_{f}(G) \coloneqq \max_{w:w\neq 0}\frac{w(V(G))}{\alpha_{w}(G)},$$

where $\alpha_{w}(G)=\max_{I\in \mathcal{I}(G)}{w(I)}.$ The Hall ratio and the fractional chromatic number of a graph provide lower bounds for the chromatic number of a graph. It is easy to see that the Hall ratio of a graph is also a lower bound for the fractional chromatic number by only considering discrete $w:V(G)\rightarrow \{0,1\}$.
So, we have that

$$\rho(G) \le \chi_f(G) \le \chi(G).$$

Equality holds when the values are equal to $2$.
Classically, there is no upper bound for the chromatic number of a graph as a function of its fractional chromatic number since there are Kneser graphs with fractional chromatic number arbitrarily close to $2$ and arbitrarily large chromatic number \cite{lovasz1978kneser}.

Johnson Jr~\cite{johnson2009fractional} asked whether $\chi_f(G)$ could be bounded by a (linear) function of $\rho(G)$, and this was later independently conjectured by Harris~\cite{harris2019some}.
Johnson Jr~\cite{johnson2009fractional} proved that there are graphs for which $\chi_f(G) - \rho(G)$ is arbitrarily large.
Daneshgar, Hilton, and Johnson Jr.~\cite{daneshgar2001relations} and Barnett~\cite{barnett2016fractional} constructed graphs with $\chi_f (G) \ge \frac{6}{5} \rho(G)$ and $\chi_f(G) \ge \frac{343}{282}\rho(G)$, respectively.
Blumenthal, Lidick\'{y}, Martin, Norin, Pfender, and Volec~\cite{blumenthal2022counterexamples} disproved Harris's conjecture and further showed that the fractional chromatic number is not bounded by any polynomial function of the Hall ratio.

This still left open the possibility of there being some fast growing function bounding the fractional chromatic number in terms of the Hall ratio until Dvo{\v{r}}{\'a}k, Ossona de Mendez, and Wu~\cite{dvorak2020} proved that there exist graphs with unbounded fractional chromatic number and Hall ratio at most $18$.
This was very recently improved by Rigaud and Walczak~\cite{RW} who showed that Burling graphs have arbitrarily large fractional chromatic number but Hall ratio less than $3$. Steiner~\cite{steiner2025fractional} also recently gave another construction of graphs with arbitrarily large fractional chromatic number and Hall ratio at most $3+ \epsilon$ for any $\epsilon>0$.

We prove a recent conjecture of Walczak that there are graphs with arbitrarily large fractional chromatic number and with Hall ratio arbitrarily close to 2.
Thus Hall ratio and fractional chromatic number are separated in exactly the same way as fractional chromatic number and chromatic number.
Our construction also happens to have arbitrarily large girth.

\begin{theorem}\label{thm:main}
For every $\varepsilon,K>0$ and every integer $g\ge3$, there exists a graph $G$ of girth at least $g$ such that
\[
 \chi_f(G)\ge K
 \qquad\text{and}\qquad
 \rho(G)\le2+\varepsilon.
\]
\end{theorem}

This is best possible as it is easy to check that a graph is bipartite if and only if $\rho(G)\leq 2$. In particular, any graph that is not bipartite contains some odd cycle $C_{2k+1}$ and hence has Hall ratio at least $2+1/k$.
In contrast to this, Bitonti, Illingworth, Noohi, and Tan~\cite{bitonti2026hypergraphs} recently showed that for every $k\ge 3$, there are $k$-uniform hypergraphs with
Hall ratio exactly $k/(k-1)$ and arbitrarily large fractional chromatic number.

Our proof of \cref{thm:main} is based on the construction of Dvo{\v{r}}{\'a}k, Ossona de Mendez, and Wu~\cite{dvorak2020}, who obtained their Hall ratio at most $18$ as a consequence of other results.
They proved that graphs with large average degree contain 1-subdivisions of graphs with large fractional chromatic number and also constructed graphs of large average degree such that every graph whose $1$-subdivision appears as a subgraph of $G$ has Hall ratio at most $18$.
By simplifying their construction to obtain a more direct construction for Hall ratio, one obtains graphs similar to those in \cite{steiner2025fractional} with arbitrarily large fractional chromatic number and Hall ratio at most $3+\epsilon$ (or $2.8 + \epsilon$ with a little more analysis).
Getting the Hall ratio all the way down to $2+\epsilon$ is trickier and requires augmenting part of the probabilistic construction with an auxiliary graph with large (odd) girth and Hall ratio (such as those constructed by Erd{\H{o}}s~\cite{erdos1959graph}).

\section{Proof}

Before proving~\cref{thm:main}, we first give some basic definitions.

The \emph{girth} of a graph $G$ is equal to the length of its shortest cycle, while its \emph{odd girth} is equal to the length of its shortest odd cycle.
The \emph{maximum average degree}, $\mad(G)$, of a graph $G$ is equal to the maximum of the average degree across all non-empty subgraphs $H$ of $G$, and by convention $\mad(\emptyset)=0$.

We denote the \emph{induced subgraph} of a graph $G$ on vertex set $X$ by \emph{$G[X]$}.
The vertex set of a graph $G$ is denoted by $V(G)$.

In our proof of~\cref{thm:main}, we require the following structural lemma, which shall provide the desired large independent set in certain subgraphs of our random construction.

\begin{lemma}\label{lem:structural}
    Let $g\geq 3$ and $k\geq2$ be integers, let $\eta>0$, and let $G$ and $H$ be graphs. Suppose $\varphi:V(G) \to V(H)$ is a homomorphism such that
    \begin{itemize}
        \item $G$ has girth at least $g$,
        \item $H$ has odd girth at least $2k+1$, and
        \item there exists $h\in V(H)$ such that $\mad(G-\varphi^{-1}(h))\le 2 + \eta$.
    \end{itemize}
    Then, 
    \[
    \alpha(G) \geq \frac{1}{2}\left(1-\eta - \frac{1}{g} - \frac{1}{k}\right)v(G).
    \]
\end{lemma}

\begin{proof}
Let $G'=G-\varphi^{-1}(h)$.
Successively delete vertices of degree at most one from $G'$, and let $X$ be the set of deleted vertices.
    Then $G'-X$ has minimum degree at least 2 and maximum average degree at most $2 + \eta$.
    Let $Y$ be the vertices of $G'-X$ with degree at least 3.
    Then, 
    \[
    |Y|\le \eta v(G'-X)\le \eta v(G') \le \eta v(G).
    \]
     So, no two cycles of $G'-X-Y$ intersect.  But since no cycle of $G'$ contains a vertex of $X$, this still holds for $G'-Y$, that is, no two cycles of $G'-Y$ intersect. 
    Now choose some vertex set $Z$ of $G'-Y$ containing exactly one vertex from each cycle of $G'-Y$.
    Then $F=G'-Y-Z$ is a forest and 
    \[
    |Z|\le \frac{1}{g}v(G'-Y)
    \le \frac{1}{g} v(G')
    \le \frac{1}{g} v(G)
    \]
    since $G$ and therefore $G'-Y$ has girth at least $g$.

    Let $R$ be a set of vertices of $F$ such that each connected component of $F$ contains exactly one vertex of $R$. For each $0\le i < k$, let $M_i$ be the vertices of $F$ whose distance in $F$ from $R$ is equal to $i\pmod{k}$.
    Then, $M_0,\ldots, M_{k-1}$ is a partition of $V(F)$, so there exists some $0\le i < k$ such that 
    \[
    |M_i|\le \frac{1}{k}v(F)\le \frac{1}{k}v(G).
    \]
    Let $F'=F-M_i$.
    Then $F'$ is a forest in which each connected component has diameter at most $2k-3$.

    Let $G^*=G-Y-Z-M_i$.
    Then 
    \[
    v(G^*)\ge \left(1-\eta - \frac{1}{g} - \frac{1}{k}\right)v(G).
    \]
    Since $F'=G^*-\varphi^{-1}(h)$, every cycle of $G^*$ contains a vertex of $\varphi^{-1}(h)$.
    Since $\varphi:V(G) \to V(H)$ is a homomorphism and $H$ has odd girth at least $2k+1$, every walk of $G$ starting and ending in $\varphi^{-1}(h)$, with interior in $G - \varphi^{-1}(h)$, and with all vertices except possibly its ends distinct, either has even length or odd length at least $2k+1$.
    However, since $F'$ is a forest in which every connected component has diameter at most $2k-3$, we conclude that all such walks in $G^*$ have length at most $2k-1$ and
therefore have even length.
    Since $\varphi^{-1}(h)$ is an independent set, every
cycle of $G^*$ splits into such walks between consecutive vertices of
$\varphi^{-1}(h)$. Thus every cycle of $G^*$ has even length, so $G^*$ is
bipartite. Hence,
    \[
    \alpha(G) \geq \alpha(G^*) \ge \frac{1}{2}v(G^*)
    \ge \frac{1}{2}\left(1-\eta - \frac{1}{g} - \frac{1}{k}\right)v(G),
    \]
    as desired.
\end{proof}

We are now ready to prove~\cref{thm:main}.

\begin{proof}[Proof of~\cref{thm:main}] Let
\[
 \eta=\frac{\varepsilon}{4(2+\varepsilon)}.
\]
By increasing the prescribed girth $g$ if necessary, we may assume $1/g<\eta$. Choose an integer $k\ge2$ and a constant $C>2$ such that $1/k<\eta$ and $2/C<\eta$. Then
\begin{equation}\label{eq:errors}
 \eta+\frac1g+\frac1k+\frac2C
 <4\eta=\frac{\varepsilon}{2+\varepsilon}.
\end{equation}
Our construction is a random blow-up of an auxiliary graph obtained as follows. 
Choose an auxiliary graph $F$ of (odd) girth at least $2k$ with
\[
 \alpha(F)\le\frac{v(F)}{4K}
\]
(note that such graphs exist, for instance by Erd{\H{o}}s's~\cite{erdos1959graph} probabilistic construction).
Write $V(F)=[M]$. Set $\delta=1/(4K)$, and choose an integer $d$ such that
\[
 c\coloneqq d\delta^2-2\log2>0.
\]
Put $\beta=\eta/2$, and choose $R=2^\ell$ with
\[
 R>\frac{1+\beta}{\beta}=1+\frac2\eta.
\]

For sufficiently large $n$, take disjoint sets $V_1,\ldots,V_M$ with
\[
 N_i\coloneqq|V_i|=\left\lfloor n^{1-\lambda R^i}\right\rfloor,
 \qquad \text{ and choose } \lambda=\frac1{\sqrt{\log n}}.
\]
Construct a random graph $G$ on their union as follows.
For every $ij\in E(F)$ with $i<j$, each vertex of $V_i$ independently chooses a uniformly random $d$-element subset of $V_j$ as its neighbours.
Note that for large $n$ we have $N_M\ge d$, so these choices are well-defined.
Note that the map $\varphi(v)=i$ for $v\in V_i$ is a homomorphism from $G$ to $F$.

We have $N_M=n^{1-o(1)}$ and $N_{i+1}/N_i\to0$.
Thus, for sufficiently large $n$,
\begin{equation}\label{eq:tails}
 v(G)<CN_1,
 \qquad
 \sum_{j=i+1}^M N_j\le2N_{i+1}\quad(1\le i<M).
\end{equation}

Fix an edge $ij\in E(F)$ with $i<j$, a vertex $u\in V_i$,
and a set $S\subseteq V_j$ of $a\le d$ prescribed vertices.
The neighbourhood of $u$ in $V_j$ is a uniformly random
$d$-element subset of $V_j$. Of the $\binom{N_j}{d}$ possible
choices, exactly $\binom{N_j-a}{d-a}$ contain $S$. Hence
\[
 \mathbb P[S\subseteq N_G(u)]
 =\frac{\binom{N_j-a}{d-a}}{\binom{N_j}{d}}
 =\prod_{r=0}^{a-1}\frac{d-r}{N_j-r}
 \le\left(\frac d{N_j}\right)^a,
\]
where the inequality follows from
$(d-r)/(N_j-r)\le d/N_j$, since $d\le N_j$.
If $a>d$, the probability is zero.
Thus, for any prescribed edge set $E_0$ in \(G\) such that for every edge $uv\in E_0$, $\varphi(u)\varphi(v)\in E(F)$
we have
\begin{equation}\label{eq:edges}
 \Pr[E_0\subseteq E(G)]
 \le\prod_{\substack{uv\in E_0\\u\in V_i,\ v\in V_j,\ i<j}}\frac d{N_j}.
\end{equation}
Next we assign weights to the vertices of \(G\) for showing the lower bound on the fractional chromatic number as described in the introduction.
Give every vertex of $V_i$ weight $1/N_i$.
For each independent set $I$ of $G$, define
\[
 J_I=\{i\in[M]:|I\cap V_i|\ge\delta N_i\}.
\]

\begin{claim}\label{clm:heavy-sets}
With high probability, the set $J_I$ is independent in $F$ for every independent set $I$ of $G$.
Consequently, simultaneously for all independent sets $I$ of $G$,
\begin{equation}\label{eq:weight}
 w(I)\le\delta M+\alpha(F).
\end{equation}
\end{claim}

\begin{claimproof}
Fix $ij\in E(F)$ with $i<j$, and sets $A\subseteq V_i$, $B\subseteq V_j$ with $|A|\ge\delta N_i$ and $|B|\ge\delta N_j$. Then
\begin{align*}
 \Pr[e_G(A,B)=0]
 &=\left(\frac{\binom{N_j-|B|}{d}}{\binom{N_j}{d}}\right)^{|A|}\\
 &\le\exp\!\left(-\frac{d|A||B|}{N_j}\right)
 \le\exp(-d\delta^2N_i).
\end{align*}
There are at most $2^{N_i+N_j}\le2^{2N_i}$ pairs $A,B$. Thus the probability that such an edgeless pair exists for any auxiliary edge is at most
\[
 M^2\exp(-cN_M)=o(1).
\]
Outside this event, let $I$ be any independent set of $G$. If $ij\in E(F)$ had both endpoints in $J_I$, then $A=I\cap V_i$ and $B=I\cap V_j$ would satisfy $|A|\ge\delta N_i$ and $|B|\ge\delta N_j$, but $e_G(A,B)=0$, a contradiction. Thus $J_I$ is independent in $F$ and $|J_I|\le\alpha(F)$. The indices outside $J_I$ each contribute less than $\delta$ to $w(I)$, while each index in $J_I$ contributes at most one. Hence
\[
 w(I)=\sum_{i=1}^M\frac{|I\cap V_i|}{N_i}
 \le\delta(M-|J_I|)+|J_I|
 \le\delta M+\alpha(F).\qedhere
\]
\end{claimproof}

\begin{claim}\label{clm:small-mad}
With high probability the following holds simultaneously for every $m\in[M]$: every non-empty subgraph
\[
 H\subseteq G[V_1\cup\cdots\cup V_{m-1}]
 \quad\text{with}\quad v(H)\le CN_m
\]
satisfies
\begin{equation}\label{eq:sparse}
 \mad(H)\le2+\eta.
\end{equation}
\end{claim}

\begin{claimproof}For $m=1$, the graph on the first $m-1$ parts is empty, so the assertion is vacuous. For $2\le m\le M$ and $1\le s\le\lfloor CN_m\rfloor$, let $\mathcal B_{m,s}$ be the event that $G[V_1\cup\cdots\cup V_{m-1}]$ contains a subgraph $H$ with $v(H)=s$ and $e(H)\ge(1+\beta)s$. Set $t=\lceil(1+\beta)s\rceil$. By~\eqref{eq:edges},
\[
 \Pr[\mathcal B_{m,s}]
 \le\binom{Mn}{s}\binom{\binom s2}{t}
       \left(\frac d{N_{m-1}}\right)^t.
\]
If $t>\binom s2$, the event is empty. Otherwise,
\[
 \Pr[\mathcal B_{m,s}]
 \le\left(\frac{eMn}{s}\right)^s
       \left(\frac{eds}{2(1+\beta)N_{m-1}}\right)^t.
\]
Since $s\le CN_m$ and $N_m/N_{m-1}\to0$, the base of the second factor is less than one for large $n$. Hence, with
\[
 A=eM\left(\frac{ed}{2(1+\beta)}\right)^{1+\beta},
\]
we obtain
\[
 \Pr[\mathcal B_{m,s}]
 \le\left[A\frac{ns^\beta}{N_{m-1}^{1+\beta}}\right]^s
 \le\left[AC^\beta\frac{nN_m^\beta}{N_{m-1}^{1+\beta}}\right]^s.
\]
Our choice of $R$ gives
\[
 \frac{nN_m^\beta}{N_{m-1}^{1+\beta}}
 =(1+o(1))\exp\!\left(-R^{m-1}(\beta R-1-\beta)\sqrt{\log n}\right)
 \longrightarrow0.
\]
Since $M$ is fixed, there exists $b_n\to0$ such that $\Pr[\mathcal B_{m,s}]\le b_n^s$ for all these $m,s$. Consequently,
\[
 \Pr\!\left[\bigcup_{m=2}^M\ \bigcup_{s=1}^{\lfloor CN_m\rfloor}\mathcal B_{m,s}\right]
 \le\frac{Mb_n}{1-b_n}=o(1).
\]
Outside this event, every non-empty subgraph $H$ of the first $m-1$ parts with $v(H)\le CN_m$ satisfies $e(H)<(1+\beta)v(H)$. Every non-empty subgraph $H'\subseteq H$ also lies in these parts and has at most $CN_m$ vertices, so
\[
 \frac{2e(H')}{v(H')}<2(1+\beta)=2+\eta.
\]
Taking the maximum over all such $H'$ gives $\mad(H)\le2+\eta$. 
\end{claimproof}

Now we are ready to put together~\cref{lem:structural} with the two claims proved above to finish the proof. 

We first pass to a subgraph of $G$ of large girth. Let $Z$ count the cycles of length less than $g$ in $G$. By~\eqref{eq:edges},
\[
 \Ex[Z]\le\sum_{r=3}^{g-1}\frac{(Mn)^r}{2r}
          \left(\frac d{N_M}\right)^r=n^{o(1)},
\]
where an empty sum is zero. Markov's inequality gives
\[
 \Pr[Z>n^{1/2}]\le n^{-1/2+o(1)}=o(1).
\]
Choose an outcome satisfying~\eqref{eq:sparse} and~\eqref{eq:weight} and having at most $n^{1/2}$ cycles of length less than $g$.
Choose one vertex from each such cycle, add them to a set $D$.
We delete $D$. We will continue to denote the resulting graph by $G$, $N_i$ will denote the original class sizes and we will keep weight $1/N_i$ on each surviving vertex of $V_i$. Thus $G$ now has girth at least $g$ and still admits the homomorphism $\varphi:G\to F$.

 Since $|D|\le n^{1/2}$,
\[
 w(D)\le\frac{n^{1/2}}{N_M}=o(1),
 \qquad w(V(G))=M-o(1).
\]
The graph after deletion is an induced subgraph of the graph before deletion. Thus~\eqref{eq:weight} still holds for its independent sets, and
\[
 \alpha_w(G)\le\delta M+\alpha(F)\le\frac{M}{2K}.
\]
Consequently, for sufficiently large $n$,
\[
 \chi_f(G)\ge\frac{M-o(1)}{M/(2K)}\ge K.
\]
Property~\eqref{eq:sparse} also survives the deletion.

Let $H\subseteq G$ be a non-empty subgraph and put $s=v(H)$. Choose $m$ to be the largest index with $s<CN_m$. Such an index exists by~\eqref{eq:tails}. Let
\[
 H'=H\bigl[V(H)\cap(V_1\cup\cdots\cup V_m)\bigr].
\]
If $m<M$, maximality gives $s\ge CN_{m+1}$. Hence, by~\eqref{eq:tails}, at most $2N_{m+1}\le2s/C$ vertices were discarded. If $m=M$, none were discarded. In all cases,
\[
 v(H')\ge(1-2/C)s.
\]
Set $A=V(H')\cap V_m$. The graph $H'-A$ is contained in the first $m-1$ classes and has fewer than $CN_m$ vertices. By~\eqref{eq:sparse},
\[
 \mad(H'-A)\le2+\eta.
\]
The graph $H'$ has girth at least $g$, and the restricted homomorphism $\varphi:H'\to F$ has $A=\varphi^{-1}(m)$. \Cref{lem:structural} therefore gives
\begin{align*}
 \alpha(H)\ge\alpha(H')
 &\ge\frac12\left(1-\eta-\frac1g-\frac1k\right)v(H')\\
 &\ge\frac12\left(1-\eta-\frac1g-\frac1k-\frac2C\right)s\\
 &\ge\frac12\left(1-\frac{\varepsilon}{2+\varepsilon}\right)s=\frac{s}{2+\varepsilon},
\end{align*}
using~\eqref{eq:errors}. This holds for every non-empty subgraph $H\subseteq G$, so $\rho(G)\le2+\varepsilon$.
\end{proof}

\textbf{Remark.} Note that our proof also yields a quantitative bound which we skipped for the presentation. However, one can check that  our proof  gives for every fixed $\varepsilon>0$, and girth $g\geq 3$, and all sufficiently large $n$, there are $n$-vertex graphs of girth at least $g$ and Hall ratio at most $2+\varepsilon$ with fractional chromatic number at least $(\log{\log{n}})^{\Omega(\varepsilon)}$.

\section*{Acknowledgements}

This work was initiated at the 2024 New Perspectives in Colouring and
Structure workshop in Banff and completed at the January 2026 Barbados
Graph Theory Workshop. We are grateful to the organisers and participants
for providing an excellent research environment.

We thank Matija Bucić, Rose McCarty, Raphael Steiner and Bartosz Walczak
for helpful discussions. In particular, we thank Raphael Steiner for
identifying a gap in our original argument for the bound $2+\epsilon$.
That argument gives a Hall ratio bound of $3+\epsilon$, which can be
improved to $2.8+\epsilon$ with further analysis. We subsequently further
developed the proof to the one presented here, which achieves the optimal bound
$2+\epsilon$. Our work was carried out independently of Steiner's~\cite{steiner2025fractional} work
on the same question.

\section*{Statement of AI use}

The use of AI was limited to the final proofreading of the paper.

\bibliographystyle{alpha}
\bibliography{literature}

\end{document}